\documentclass[10pt]{article}
\usepackage{flafter,amsmath,amssymb,latexsym,psfrag,graphicx,color,indentfirst}
\usepackage{amsthm}
\usepackage[margin=2.5cm]{geometry}
\usepackage{float}
\usepackage{booktabs}
\usepackage{multirow} 
\usepackage{subfig}

\usepackage[colorlinks,
linktocpage=true,
linkcolor=black,
citecolor=black,
urlcolor=black,
anchorcolor=black
]{hyperref}

\usepackage[numbers,sort&compress]{natbib}

\DeclareGraphicsExtensions{.eps,.pdf,.jpg,.png}
\allowdisplaybreaks

\newtheorem{theorem}{Theorem}[section]

\newtheorem{lemma}[theorem]{Lemma}

\newtheorem{prop}[theorem]{Proposition}
\newtheorem{assumption}[theorem]{Assumption}
\newtheorem{example}[theorem]{Example}

\numberwithin{equation}{section}
\numberwithin{figure}{section}

\begin{document}

\begin{sloppypar}
\setlength\arraycolsep{2pt}
\date{\today}

\title{Stability and convergence of the method of fundamental solutions for three-dimensional Helmholtz problems}
\author{Shutong Hou$^{1}$, Yunxin Gao$^{2,}$\footnote{Corresponding author, E-mail: 230268275@seu.edu.cn}
\\$^1$School of Mathematics and Statistics, Central China Normal University, \\
Wuhan 430079, People’s Republic of China\;
\\$^2$School of Mathematics, Southeast University, Nanjing 210096, P.R. China\,
\\E-mail: sthou@ccnu.edu.cn, 230268275@seu.edu.cn
}

\maketitle
\begin{abstract}
The method of fundamental solutions (MFS) is a meshless numerical method for solving boundary value problems. This method approximates solutions as linear combinations of fundamental solutions with source points located outside the physical domain. Despite its effectiveness, the MFS often suffers from ill-conditioned linear systems and large source coefficients, which may compromise numerical stability. In this paper, we investigate the convergence and stability of the MFS for the three-dimensional Helmholtz equation, with particular emphasis on the relationship between analytic continuation and the placement of source points. For a ball, we employ spherical harmonic analysis to establish constructive convergence estimates and explicit bounds on the source strength, identifying sufficient conditions on the source radius that ensure both convergence and stability. We extend the analysis to general analytic domains using analytic single-layer representations and Gaussian quadrature, obtaining root-exponential convergence with uniformly bounded source strength. We also establish a necessary analytic continuation condition for bounded total source strength and derive regularized coefficient recovery using truncated singular value decomposition. Numerical experiments illustrate the theoretical results and demonstrate the effects of source placement and regularization on approximation accuracy and numerical stability.

\bigskip
{\bf Keywords.} Method of fundamental solutions; Helmholtz equation; Analytic continuation.\\

{\bf MSC(2020): } 65N12, 65N15, 65N35.

\end{abstract}

\section{Introduction}
Time-harmonic acoustic wave propagation and scattering are governed by boundary value problems for the Helmholtz equation, for which boundary approximation methods offer a natural reduction in computational dimension. The MFS approximates the solution by a finite linear combination of fundamental solutions whose singularities are located outside the physical domain. Since each basis function satisfies the governing equation exactly in the domain, the approximation is constructed by enforcing the prescribed boundary conditions. This approach avoids volume meshing and the evaluation of singular boundary integrals, making the MFS particularly attractive for problems involving curved boundaries. For comprehensive reviews of the development and applications of the MFS, we refer to \cite{C-H2020,F-K-M2003}.

Despite its simple formulation, the accuracy and numerical stability of the MFS depend strongly on the placement of source points. The source configuration influences both the approximation space and the magnitude of the coefficients required to represent the solution. Moreover, the resulting linear systems are often severely ill-conditioned. The effects of ill-conditioning on the MFS have been investigated for Laplace problems in \cite{Kitagawa1988} and for Helmholtz problems in \cite{B-B2008}. Although closely related, approximation accuracy and coefficient stability are distinct issues: a small boundary residual does not necessarily imply bounded source coefficients or insensitivity of the approximated field to coefficient perturbations. Therefore, source placement, approximation accuracy, and numerical stability must be considered jointly.

The mathematical foundations of approximation by fundamental solutions for elliptic boundary value problems were established in \cite{Bogomolny1985}. Subsequent studies further investigated the density and approximation properties of fundamental solutions, admissible source configurations, and the influence of fictitious boundary geometry on numerical performance \cite{Alves2009}. For three-dimensional Laplace and Poisson problems, the paper \cite{Li2008} derived convergence results in spherical geometry, providing a relevant foundation for the spherical harmonic analysis of the Helmholtz equation. For the two-dimensional Helmholtz equation, \cite{B-B2008} established convergence estimates and investigated the relationship between source coefficient growth and the location of the source circle relative to singularities of the analytically continued solution. The same study also explored extensions to general analytic planar domains through conjectures and numerical experiments. These findings highlight the importance of controlling source coefficient magnitudes when assessing the convergence and attainable numerical accuracy of the MFS.

More recently, quantitative approximation results for three-dimensional problems were established in \cite{H-I-M2024}. Their analysis considers a general class of constant-coefficient elliptic operators, including the Helmholtz operator, and derives approximation estimates in $C^m$ norms under suitable analytic continuation and source-surface discretization assumptions. In particular, an $O(h)$ approximation estimate is obtained in terms of the source-surface discretization parameter $h$. For exterior Helmholtz scattering problems, \cite{A-A2024} established density and convergence results in two and three dimensions and investigated the computation of scattering resonances. These developments provide a theoretical foundation for further investigating how analytic continuation and source-surface discretization can be exploited to construct MFS approximations with rapid convergence and controlled source strength.

Numerical stabilization provides a complementary approach to addressing the difficulties associated with ill-conditioning. In \cite{Antunes2018}, a change-of-basis technique was introduced for two-dimensional Helmholtz problems, while \cite{A-C-S2024} developed an MFS-SVD formulation in polar and elliptic coordinates. For three-dimensional Laplace problems, \cite{A-S-S2025} combined spherical harmonic expansions with QR factorization and singular value decomposition to improve the conditioning of MFS approximations. More generally, a frame approximation theory explains the role of small-norm representations, regularization, and oversampling in obtaining accurate approximations from ill-conditioned systems \cite{A-H2019,A-H2020}. These developments highlight the importance of distinguishing between the existence of approximations with bounded source strength and the stable recovery of their coefficients from sampled boundary data.

In this paper, we develop a constructive convergence and stability analysis of the MFS for the three-dimensional Helmholtz equation at a fixed wavenumber. We first consider a ball of radius $a>0$, with source points distributed on a concentric sphere of radius $R>a$. Using spherical harmonic expansions, we establish a connection between the exponential decay of the boundary-data coefficients and the analytic continuation of Helmholtz solutions beyond the physical ball. We then employ a positive spherical cubature rule to discretize a truncated single-layer density, yielding an explicit MFS approximation with quantitative boundary error estimates. These estimates account for both spectral truncation and quadrature errors and characterize their dependence on the source radius. Writing $q=R/a$ and denoting the spectral decay parameter by $\rho>1$, we establish uniform bounds on the quadrature-weighted source strength when $1<q<\rho$, together with explicit growth estimates for the remaining source-radius regimes. These results also provide bounds on the sensitivity of the approximated field to relative perturbations in the source coefficients.

We further extend the analysis to general domains with real-analytic boundaries. Assuming that the solution admits a regular Helmholtz continuation to an open neighborhood of the closure of a domain enclosed by a separated analytic source surface, we establish a single-layer representation with an analytic density. Under suitable analytic surface-parametrization assumptions, tensor-product Gauss--Legendre quadrature yields a constructive MFS approximation with root-exponential convergence in the number of source points. We also establish uniform bounds on both the total absolute source strength and the quadrature-weighted coefficient norm. Conversely, we show that failure of Helmholtz continuation throughout the domain enclosed by the source surface forces the total source strength of any boundary-convergent MFS sequence to diverge. Finally, we introduce a boundary sampling condition relating continuous and discrete boundary errors and derive error and source-strength estimates for coefficient recovery from noisy Dirichlet data using truncated singular value decomposition. 

The remainder of this paper is organized as follows. Section~\ref{sec:MFS for the Helmholtz equation} introduces the formulation of the MFS for the three-dimensional Helmholtz equation. Section~\ref{sec:MSF on the ball} develops the constructive convergence and source strength analysis on a ball. Section~\ref{sec:MSF on a general domain} extends the analysis to general analytic domains and investigates regularized coefficient recovery. Section~\ref{sec:Numerical experiment} presents numerical experiments illustrating the convergence and stability results. Finally, Section \ref{sec:Conclusion} presents the conclusions.

\section{The MFS for the Helmholtz equation in three dimensions}
\label{sec:MFS for the Helmholtz equation}
In this section, we present the formulation of the MFS for the three-dimensional Helmholtz equation.

Let $\Omega\subset\mathbb{R}^3$ be a bounded, connected domain with analytic boundary $\partial\Omega$. We consider the Dirichlet boundary value problem
\begin{equation}
    \left\{
\begin{aligned}
& \Delta u + k^2 u=0 & \quad   & \mathrm{in}\  \Omega, \\
& u = f  & \quad  & \mathrm{on} \ \partial \Omega, 
\end{aligned}
\right.
\label{eq:Helmholtz equation}
\end{equation}
where $k>0$ is a fixed wavenumber and $f$ denotes the prescribed Dirichlet boundary data. For admissible boundary data $f$, the problem \eqref{eq:Helmholtz equation} is uniquely solvable for every $f$ if and only if $k^2$ is not a Dirichlet eigenvalue of the negative Laplacian on $\Omega$, namely,
\begin{equation}
k^2 \notin \sigma(-\Delta_{\Omega,\,D}),
\label{eq:nonresonance}
\end{equation}
where $-\Delta_{\Omega,\,D}$ denotes the Dirichlet Laplacian on $\Omega$ and $\sigma(-\Delta_{\Omega,\,D})$ is its spectrum.

The basic idea of the MFS is to approximate the solution $u$ by a finite linear combination of fundamental solutions:
\begin{equation}
u_N(x) :=\sum_{j=1}^N \alpha_j \Phi_k(x,\,y_j),  \qquad y_j \in\mathbb{R}^3 \setminus\overline\Omega,
\label{eq:mfs}
\end{equation}
where 
\begin{equation}
\Phi_k(x,\,y) =\frac{e^{ik|x-y|}}{4\pi |x-y|}
\label{eq:fundamental}
\end{equation}
is the fundamental solution of the three-dimensional Helmholtz equation. Here, $N$ denotes the number of approximating functions, $\alpha_j$ is the unknown coefficient, and $y_j$ is the corresponding source point. We assume that all source points lie on a fixed closed surface $\Gamma\subset\mathbb{R}^3\setminus\overline{\Omega}$, which is separated from $\partial\Omega$ by a positive distance, that is,
\begin{equation*}
\mathrm{dist}(\Gamma,\,\partial\Omega) :=\min |x-y|>0, \quad x\in\partial\Omega, \ y\in \Gamma.
\end{equation*}
Consequently, each fundamental solution $\Phi_k(\cdot,\,y_j)$, and hence $u_N$, satisfies the Helmholtz equation in a neighborhood of $\overline{\Omega}$.

The MFS approximation can be viewed as a discrete analogue of a single-layer potential. More precisely, for a suitable density function $g\in L^1(\Gamma)$, we consider the approximation
\begin{equation}
u(x) \approx \int_\Gamma \Phi_k(x,\,y) g(y) dS_y, \qquad  x\in \Omega.
\label{eq:single-layer approx of u}
\end{equation}
Replacing the density function $g$ by $\mu_N := \sum_{j=1}^{N} \alpha_j \delta(y-y_j)$, where $\delta$ denotes the Dirac delta function, yields precisely the MFS approximation \eqref{eq:mfs}.

We investigate the convergence of the MFS approximation in terms of the boundary error
\begin{equation*}
\mathrm{E}_N := \| u_N -f \|_{L^2(\partial\Omega)}.
\end{equation*}
Under the nonresonance condition \eqref{eq:nonresonance}, the boundary-to-interior stability estimate for the Helmholtz equation implies that there exists a constant $C_{\Omega,\,k}>0$, depending only on $\Omega$ and $k$, such that
\begin{equation*}
\| u_N -u \|_{L^2(\Omega)} \leq  C_{\Omega,k} \| u_N -f \|_{L^2(\partial\Omega)}.
\end{equation*}
Consequently, convergence of the MFS approximation in the boundary $L^2$ norm implies convergence in $L^2(\Omega)$.

\section{The MFS on a ball}
\label{sec:MSF on the ball}
In this section, we investigate the MFS for the Helmholtz equation on a ball. We first establish the relationship between the exponential decay of spherical harmonic coefficients and the analytic continuation of Helmholtz solutions. Based on this relationship, we construct an MFS approximation and derive quantitative convergence estimates for the boundary error. We then analyze the stability of the MFS with respect to perturbations in the source coefficients and identify a sufficient condition on the source radius that ensures both convergence and uniformly bounded source strength. 

\subsection{Spherical-harmonic spectrum and analytic continuation}
Let 
\begin{equation*}
    \Omega=B_a :=B(0,\,a)
\end{equation*}
be a ball of radius $a>0$, and let $\Gamma=\partial B_R$ be the source sphere of radius $R>a$. Define
\begin{equation*}
q:=R/a>1.
\end{equation*}
For each $\ell\geq 0$, let $\{Y_{\ell m}:-\ell\leq m\leq\ell\}$ be an orthonormal basis of spherical harmonics of degree $\ell$ on the unit sphere $\mathbb{S}^2$, and define
\begin{equation*}
\mathcal{H}_\ell :=\mathrm{span}\{Y_{\ell m}:-\ell\le m\le\ell\},
\qquad \mathcal{P}_L :=\bigoplus_{\ell=0}^{L}\mathcal{H}_\ell, \ L\geq 1.
\end{equation*}
By the addition theorem for spherical harmonics (see \cite[Section~2.2]{A-H2012}), we have
\begin{equation*}
\sum_{m=-\ell}^{\ell} | Y_{\ell m} |^2 =\frac{2\ell+1}{4\pi}, \qquad \dim\mathcal{P}_L= (L+1)^2.
\end{equation*}

To express the boundary data on the unit sphere, we define $f_a(\hat{x}):=f(a\hat{x}),\,\hat{x}\in\mathbb{S}^2$. The function $f_a$ admits the spherical harmonic expansion
\begin{equation*}
f_a(\hat{x}) =\sum_{\ell=0}^{\infty}\sum_{m=-\ell}^{\ell} f_{\ell m}Y_{\ell m}(\hat{x}),
\end{equation*}
where the expansion converges in $L^2(\mathbb{S}^2)$ for $f\in L^2(\partial\Omega)$. For each degree $\ell$, we define
\begin{equation*}
F_\ell :=\Big( \sum_{m=-\ell}^{\ell} | f_{\ell m} |^2 \Big)^{1/2},
\end{equation*}
which represents the $L^2(\mathbb{S}^2)$ norm of the degree-$\ell$ component of $f_a$.

We impose the following spectral decay assumption on the boundary data $f$.
\begin{assumption}
\label{ass:Spectral decay of norm}
There exist constants $\rho>1$ and $C_f>0$ such that
\begin{equation}
F_\ell\leq C_f\rho^{-\ell}, \qquad \ell\geq 0,
\label{eq:analytic-bound}
\end{equation}
where $C_f$ and $\rho$ are independent of $\ell$. We refer to $\rho$ as a spectral decay parameter.
\end{assumption}

We next justify Assumption~\ref{ass:Spectral decay of norm} by establishing a connection between the exponential decay of spherical harmonic coefficients and the analytic continuation of Helmholtz solutions. This relationship also provides a theoretical foundation for the convergence analysis of the MFS.
\begin{prop}
\label{prop:continuation-radius}
Let $u$ be a regular solution of the Helmholtz equation in a neighborhood of $\overline{B_b}$ for some $b>a$. Then there exists a constant $C_{u,b}>0$, independent of $\ell$, such that \eqref{eq:analytic-bound} holds with $\rho=b/a>1$.

Conversely, suppose that \eqref{eq:nonresonance} holds and that the boundary data satisfy \eqref{eq:analytic-bound} for some $\rho>1$. Then the solution $u$ in $B_a$ admits a regular Helmholtz extension to $B_{a\rho}$.
\end{prop}

\begin{proof}
Expanding $u$ in spherical harmonics and projecting the Helmholtz equation onto each $Y_{\ell m}$, the coefficient $v_{\ell m}$ satisfies the radial ordinary differential equation
\begin{equation*}
(r^2v'_{\ell m})'+\big(k^2r^2-\ell(\ell+1) \big)v_{\ell m} =0,
\end{equation*}
where $v'_{\ell m}$ denotes differentiation with respect to $r$. Regularity at the origin excludes the spherical Neumann solution, so each radial coefficient takes the form $v_{\ell m}=c_{\ell m}j_\ell(kr)$, where $c_{\ell m}$ is a constant coefficient.

Let $U_\ell^b$ denote the norm of the degree-$\ell$ spherical harmonic coefficients of $u(b\,\cdot)$. The large-order asymptotics of spherical Bessel functions imply that $j_\ell(kb)\neq 0$ for all sufficiently large $\ell$ and that
\begin{equation*}
\left|\frac{j_\ell(ka)}{j_\ell(kb)}\right| \leq C\Big(\frac{a}{b} \Big)^\ell,
\end{equation*}
where $C>0$ is independent of $\ell$. Consequently, for all sufficiently large $\ell$, we have
\begin{equation*}
F_\ell =\left|\frac{j_\ell(ka)}{j_\ell(kb)}\right|U_\ell^b  \leq C\Big(\frac{a}{b} \Big)^\ell
\|u(b\,\cdot)\|_{L^2(\mathbb{S}^2)}.
\end{equation*}
By enlarging the constant to account for the remaining finitely many degrees, we obtain
\begin{equation*}
F_\ell\leq C_{u,b} \Big(\frac{a}{b} \Big)^\ell, \qquad \ell\geq 0.
\end{equation*}

Conversely, suppose that \eqref{eq:analytic-bound} holds for some $\rho>1$. Under \eqref{eq:nonresonance}, we have $j_\ell(ka)\neq 0$ for every $\ell\geq 0$. Consider the partial sums
\begin{equation*}
\widetilde{u}^L(r\hat{x}) :=\sum_{\ell=0}^L\sum_{m=-\ell}^{\ell} f_{\ell m}\frac{j_\ell(kr)}{j_\ell(ka)} Y_{\ell m}(\hat{x}).
\end{equation*}
Fix $b$ with $a<b<a\rho$. The large-order asymptotics of $j_\ell$ imply that, there exists a constant $C_b>0$ such that
\begin{equation*}
\left|\frac{j_\ell(kr)}{j_\ell(ka)}\right| \leq C_b\left(\frac{b}{a}\right)^\ell,
\end{equation*}
uniformly for $0\leq r\leq b$ and all sufficiently large $\ell$.

By the Cauchy--Schwarz inequality and the addition theorem, the degree-$\ell$ contribution of $\widetilde{u}^L$ satisfies
\begin{equation*}
\Big| \sum_{m=-\ell}^{\ell} f_{\ell m}\frac{j_\ell(kr)}{j_\ell(ka)} Y_{\ell m}(\hat{x}) \Big| 
\leq \Big|\frac{j_\ell(kr)}{j_\ell(ka)}\Big| F_\ell \Big(\sum_{m=-\ell}^{\ell}|Y_{\ell m}(\hat{x}) |^2 \Big)^{1/2} 
\leq C_b C_f\sqrt{\frac{2\ell+1}{4\pi}} \Big( \frac{b}{a\rho} \Big)^\ell
\end{equation*}
for all sufficiently large $\ell$. Since $b/(a\rho)<1$, the series
\begin{equation*}
\sum_{\ell=0}^{\infty}
\sqrt{2\ell+1}
\left(\frac{b}{a\rho}\right)^\ell
\end{equation*}
converges. Hence, the partial sums $\widetilde{u}^L$ converge absolutely and uniformly on $\overline{B_b}$.
Each partial sum satisfies the Helmholtz equation. Therefore, the uniform limit is a distributional solution of the Helmholtz equation in $B_b$. By elliptic regularity, the limit is a classical, real analytic solution.
Moreover, its trace on $\partial B_a$ agrees with $f$, since the spherical harmonic expansion of the limit has coefficients $f_{\ell m}$ at $r=a$. The uniqueness of the Dirichlet problem under \eqref{eq:nonresonance} then implies that the limit coincides with $u$ in $B_a$.

Since $b<a\rho$ can be chosen arbitrarily close to $a\rho$, these solutions define a regular Helmholtz extension of $u$ throughout $B_{a\rho}$. This completes the proof.
\end{proof}

As indicated by \eqref{eq:single-layer approx of u}, the MFS can be interpreted as a discretization of a single-layer potential. To analyze its approximation properties, we characterize the action of the corresponding single-layer operator on spherical harmonics.
\begin{lemma}[Spectrum of single-layer potential]
\label{lem:spectrum}
Using angular surface measure on $\mathbb{S}^2$ rather than physical surface measure on $\Gamma$, we define the operator $S_R:L^2(\mathbb{S}^2)\to L^2(\mathbb{S}^2)$ by
\begin{equation*}
(S_R g)(\hat{x}) :=\int_{\mathbb{S}^2}\Phi_k(a\hat{x},R\hat{y})g(\hat{y})\,\mathrm{d}\hat{y}, \quad \hat{x}\in\mathbb{S}^2.
\end{equation*}
Then the spherical harmonics are eigenfunctions of $S_R$, with
\begin{equation}
S_RY_{\ell m}=s_\ell Y_{\ell m}, \quad s_\ell=\mathrm{i} k j_\ell(ka) h_\ell^{(1)}(kR),
\label{eq:spectrum}
\end{equation}
where $j_\ell$ and $h_\ell^{(1)}$ denote the spherical Bessel function and the spherical Hankel function of the first kind, respectively, both of order $\ell$.

Under the nonresonance condition \eqref{eq:nonresonance}, we have $s_\ell\neq 0$ for every $\ell\geq 0$. Moreover, the eigenvalue satisfies the asymptotic expansion
\begin{equation}
s_\ell = \frac{q^{-\ell}}{(2\ell+1)R} \big(1+O(\ell^{-1}) \big), \quad \ell\to +\infty.
 \label{eq:spectrum-asymptotic}
\end{equation}
Consequently, there exist constants $0<c_s\leq C_s<\infty$ such that
\begin{equation}
c_s \frac{q^{-\ell}}{\ell+1} \leq | s_\ell | \leq C_s \frac{q^{-\ell}}{\ell+1}, \quad \ell\geq 0.
\label{eq:spectrum-bounds}
\end{equation}
\end{lemma}

\begin{proof}
By the spherical wave addition theorem (see \cite[Section~2.2]{A-H2012}), we have
\begin{equation}
\Phi_k(r\hat{x},\,R\hat{y})=\mathrm{i} k \sum_{\ell=0}^\infty j_\ell(kr)h_\ell^{(1)}(kR) 
\sum_{m=-\ell}^{\ell}Y_{\ell m}(\hat{x}) \overline{Y_{\ell m}(\hat{y})}, \quad \hat{x},\,\hat{y}\in\mathbb{S}^2,\ 0 \leq r<R.
\label{eq:kernel-expansion}
\end{equation}
The series converges uniformly for $0\leq r\leq r_0<R$. Setting $r=a$ and using the orthonormality of spherical harmonics, we obtain \eqref{eq:spectrum}.
For fixed $z>0$, the large-order asymptotic expansions of the spherical Bessel and Hankel functions are given by
\begin{equation*}
j_\ell(z) =\frac{z^\ell}{(2\ell+1)!!} \big(1+O(\ell^{-1}) \big), \quad
h_\ell^{(1)}(z) =-\mathrm{i}\frac{(2\ell-1)!!}{z^{\ell+1}} \big(1+O(\ell^{-1}) \big),
\end{equation*}
as $\ell\to\infty$. Substituting these expansions into \eqref{eq:spectrum} yields \eqref{eq:spectrum-asymptotic}.

It remains to establish the nonvanishing of $s_\ell$. For every real $z>0$, the spherical Hankel function satisfies
\begin{equation*}
h_\ell^{(1)}(z)=j_\ell(z)+\mathrm{i}y_\ell(z),
\end{equation*}
where $y_\ell$ denotes the spherical Neumann function of order $\ell$. Since $j_\ell(z)$ and $y_\ell(z)$ are real-valued, a zero of $h_\ell^{(1)}(z)$ would require both functions to vanish simultaneously. This is impossible because their Wronskian satisfies
\begin{equation*}
j_\ell(z)y_\ell'(z)-j_\ell'(z)y_\ell(z) =\frac{1}{z^2} \neq 0.
\end{equation*}
Therefore, we have $h_\ell^{(1)}(kR)\neq 0$.

Furthermore, if $j_\ell(ka)=0$ for some $\ell\geq 0$, then $v(r\omega) := j_\ell(kr) Y_{\ell m}(\omega)$ would be a nontrivial solution of
\begin{equation*}
    \left\{
\begin{aligned}
& \Delta v + k^2 v=0 & \quad   & \mathrm{in}\  B_a, \\
& v=0  & \quad  & \mathrm{on} \ \partial B_a.
\end{aligned}
\right.
\end{equation*}
This would imply that $k^2$ is a Dirichlet eigenvalue of the negative Laplacian on $B_a$, contradicting \eqref{eq:nonresonance}. Therefore, we obtain $j_\ell(ka)\neq 0$, and hence $s_\ell\neq 0$ for every $\ell\geq 0$.

Finally, the asymptotic expansion \eqref{eq:spectrum-asymptotic}, together with the comparability of $(2\ell+1)^{-1}$ and $(\ell+1)^{-1}$, implies that there exist constants $0<c_s\leq C_s<\infty$ such that \eqref{eq:spectrum-bounds} holds for all sufficiently large $\ell$. Since the remaining finitely many eigenvalues are nonzero, the constants can be adjusted to obtain \eqref{eq:spectrum-bounds} for every $\ell\geq 0$. This completes the proof.
\end{proof}

\subsection{Constructive convergence}
In this subsection, we construct an explicit MFS approximation on a ball and derive the corresponding boundary error estimates.

We begin by introducing a cubature rule for spherical harmonics on the unit sphere. The rule is based on the classical product construction combining Gauss--Legendre quadrature with the periodic trapezoidal rule; see \cite[Section~2]{Atkinson1982} and \cite[Section~6]{S-W2000}.
\begin{lemma}[Product cubature rule on the sphere]
\label{lem:product-cubature}
For $i=1,\,\ldots,\,L+1$, let $\xi_i,\, \eta_i$ denote the nodes and weights of the $(L+1)$-point Gauss--Legendre quadrature rule on $[-1,\,1]$, respectively. For $\iota=0,\,\ldots,\,2L$, define
\begin{equation}
\phi_\iota :=\frac{2\pi \iota}{2L+1}, \quad \hat{x}_{i\iota} :=\Big(\sqrt{1-\xi_i^2}\cos\phi_\iota,\, \sqrt{1-\xi_i^2} \sin\phi_\iota,\, \xi_i \Big), \quad
w_{i\iota} :=\frac{2\pi \eta_i}{2L+1}.
\label{eq:product-nodes} 
\end{equation}
Then, we define $N_L:=(L+1)(2L+1)$ distinct nodes on $\mathbb{S}^2$ with positive weights. Relabeling the pairs $(i,\,\iota)$ by a single index $j$, for an admissible function $\varphi$, we define the cubature functional
\begin{equation*}
Q_L \varphi :=\sum_{j=1}^{N_L}w_j \varphi(\hat{x}_j) =\sum_{i=1}^{L+1} \frac{2\pi \eta_i}{2L+1} \sum_{\iota=0}^{2L} \varphi(\hat{x}_{i\iota}).
\end{equation*}
Then the cubature rule is exact for all spherical harmonics of degree at most $2L$, namely,
\begin{equation}
Q_L \varphi =\int_{\mathbb{S}^2} \varphi(\hat{x})\, d\hat{x}, \quad \forall \varphi \in\mathcal{P}_{2L}.
\label{eq:cubature-exact}
\end{equation}
In particular, the weights satisfy $\sum\limits_{j=1}^{N_L}w_j=4\pi$.
\end{lemma}

Using this cubature rule, we now construct the MFS approximation explicitly. Based on the spectral representation \eqref{eq:spectrum}, we define the truncated single-layer density
\begin{equation*}
\tilde{g}_L:=\sum_{n=0}^L g_n, \quad  g_n:=\sum_{m=-n}^{n}\frac{f_{nm}}{s_n}Y_{nm}.
\end{equation*}
With the cubature nodes and weights from Lemma~\ref{lem:product-cubature}, we define the source points, coefficients, and corresponding MFS approximation by
\begin{equation}
y_j:=R\hat{x}_j, \quad \alpha_j:=w_j \tilde{g}_L(\hat{x}_j), \quad u_{N_L}(x):=\sum_{j=1}^{N_L} \alpha_j \Phi_k(x,\, y_j).
\label{eq:constructive-mfs}
\end{equation}
The boundary approximation error, measured with respect to the physical surface measure on $\partial B_a$, is related to the angular boundary error by
\begin{equation*}
\mathrm{E}_{N_L}=a E_L, \quad  E_L :=\|u_{N_L}(a\,\cdot)-f_a\|_{L^2(\mathbb{S}^2)}.
\end{equation*}

The following theorem establishes the exact reproduction of low-degree spherical-harmonic modes and derives quantitative boundary error estimates for the constructive MFS approximation.
\begin{theorem}
\label{thm:convergence}
Suppose that the nonresonance condition \eqref{eq:nonresonance} and the spectral decay assumption \eqref{eq:analytic-bound} hold. Then the constructive MFS approximation defined by \eqref{eq:constructive-mfs} satisfies
\begin{equation}
P_L\big(u_{N_L}(a\,\cdot)\big)=P_Lf_a,
\label{eq:low-modes-exact}
\end{equation}
where $P_L$ denotes the orthogonal projection onto $\mathcal{P}_L$.

Moreover, the boundary error satisfies
\begin{equation}
E_L \leq C\rho^{-L} +\frac{Cq^{-2L}}{\sqrt{L+1}} \sum_{n=0}^L(n+1) \Big(\frac{q^2}{\rho} \Big)^n.
\label{eq:refined-error}
\end{equation}
More precisely, the convergence rate can be characterized according to the relative sizes of $q^2$ and $\rho$ through
\begin{equation}
E_L \leq
\begin{cases}
Cq^{-2L}, & \quad q^2<\rho,\\
C(L+1)^{3/2}\rho^{-L}, & \quad q^2=\rho,\\
C(L+1)^{1/2}\rho^{-L}, & \quad q^2>\rho,
\end{cases}
\label{eq:regimes}
\end{equation}
where the constants $C$ may differ from line to line but are independent of $L$.
\end{theorem}

\begin{proof}
 We decompose the boundary error into the cubature error and the spectral truncation error. By the triangle inequality, we have
\begin{equation}
E_L \leq \underbrace{\|u_{N_L}(a\,\cdot)-S_R\tilde{g}_L\|_{L^2(\mathbb{S}^2)}}_{\text{Cubature error}} +
\underbrace{\|S_R\tilde{g}_L-f_a\|_{L^2(\mathbb{S}^2)}}_{\text{Spectral truncation error}}.
\label{eq:E_L}
\end{equation}

We first estimate the spectral truncation error. By \eqref{eq:spectrum} and the definition of $\tilde{g}_L$, we have
\begin{equation*}
S_R \tilde{g}_L =\sum_{n=0}^{L}\sum_{m=-n}^{n} f_{nm}Y_{nm}.
\end{equation*}
Hence, Parseval's identity and the spectral decay assumption \eqref{eq:analytic-bound} yield
\begin{equation}
\| f_a-S_R \tilde{g}_L \|_2^2 =\sum_{\ell>L} F_\ell^2 \leq C_f^2 \frac{\rho^{-2L-2}}{1-\rho^{-2}}.
\label{eq:spectral truncation error}
\end{equation}

We next estimate the cubature error arising from the discretization of the single-layer potential.

For any $g\in\mathcal{P}_L$, the function $|g|^2$ is the restriction to $\mathbb{S}^2$ of a polynomial of degree at most $2L$. Therefore, the cubature exactness property \eqref{eq:cubature-exact} implies the discrete isometry
\begin{equation}
\sum_{j=1}^{N_L} w_j|g(\hat{x}_j)|^2 =\|g\|_2^2, \quad g\in\mathcal{P}_L.
\label{eq:discrete-isometry}
\end{equation}
For each $g_n\in\mathcal{H}_n,\,0\leq n\leq L$, and every $\ell\geq0$, using the Cauchy--Schwarz inequality together with the product cubature rule, we obtain
\begin{equation*}
\sum_{m=-\ell}^{\ell} \Big| \sum_{j=1}^{N_L} w_jg_n(\hat{x}_j) \overline{Y_{\ell m}(\hat{x}_j)} \Big|^2 
\leq \Big( \sum_{j=1}^{N_L} w_j|g_n(\hat{x}_j)|^2 \Big)
\left(\sum_{j=1}^{N_L}w_j \sum_{m=-\ell}^{\ell} |Y_{\ell m}(\hat{x}_j)|^2 \right)
\leq (2\ell+1)\|g_n\|_2^2.
\end{equation*}

Furthermore, for $0\leq n\leq L$ and $\ell\leq2L-n$, the product $g_n\overline{Y_{\ell m}}$ is the restriction of a polynomial of degree at most $n+\ell\leq2L$. Therefore, the cubature exactness property \eqref{eq:cubature-exact} and the orthonormality of spherical harmonics imply
\begin{equation*}
\sum_{j=1}^{N_L}w_jg_n(\hat{x}_j) \overline{Y_{\ell m}(\hat{x}_j)}
=\int_{\mathbb{S}^2} g_n(\hat{x})\overline{Y_{\ell m}(\hat{x})}\,d\hat{x}=
\begin{cases}
f_{nm}/s_n, & \quad \ell=n,\\
0, & \quad \ell\neq n.
\end{cases}
\end{equation*}

For each $g_n$, define the quadrature-generated boundary trace by
\begin{equation*}
(T_Q g_n)(\hat{x}) :=\sum_{j=1}^{N_L} w_j g_n(\hat{x}_j) \Phi_k(a\hat{x},\, R\hat{x}_j).
\end{equation*}
By the kernel expansion \eqref{eq:kernel-expansion}, its degree-$\ell$ spherical-harmonic coefficient is given by
\begin{equation*}
\int_{\mathbb{S}^2} (T_Q g_n)(\hat{x}) \overline{Y_{\ell m}(\hat{x})} dS(\hat{x}) = s_\ell\sum_{j=1}^{N_L} w_jg_n(\hat{x}_j) \overline{Y_{\ell m}(\hat{x}_j)}.
\end{equation*}
Consequently, $T_Q g_n$ and $S_Rg_n=s_ng_n$ have identical spherical-harmonic coefficients for all $\ell\leq2L-n$. In particular, since $n+\ell\leq2L$ whenever $0\leq n,\ell\leq L$, summing over $n=0,\ldots,L$ yields
\begin{equation*}
P_L(T_Q\tilde{g}_L)=P_Lf_a.
\end{equation*}
Recalling that $u_{N_L}(a\,\cdot)=T_Q\tilde{g}_L$, we obtain \eqref{eq:low-modes-exact}.

Applying Parseval's identity and the preceding coefficient bound, we obtain
\begin{equation}
\|T_Q g_n-S_R g_n\|_{L^2(\mathbb{S}^2)}^2 
=\sum_{\ell>2L-n} |s_\ell|^2 \sum_{m=-\ell}^{\ell} \Big| \sum_{j=1}^{N_L} w_jg_n(\hat{x}_j) \overline{Y_{\ell m}(\hat{x}_j)} \Big|^2 
\leq \|g_n\|_{L^2(\mathbb{S}^2)}^2 \sum_{\ell>2L-n}(2\ell+1)|s_\ell|^2.
\label{eq:single-shell-alias}
\end{equation}
By the spectral bounds \eqref{eq:spectrum-bounds}, for every integer $M\geq0$, we have
\begin{equation*}
\sum_{\ell>M}(2\ell+1)|s_\ell|^2 \leq C\sum_{\ell>M}\frac{q^{-2\ell}}{\ell+1}
\leq \frac{Cq^{-2M}}{M+1}.
\end{equation*}
Taking $M=2L-n$ and noting that $2L-n\geq L$, we deduce from \eqref{eq:single-shell-alias} that
\begin{equation*}
\|T_Qg_n-S_Rg_n\|_{L^2(\mathbb{S}^2)} \leq  \frac{Cq^{-(2L-n)}}{\sqrt{L+1}} \|g_n\|_{L^2(\mathbb{S}^2)}.
\end{equation*}

On the other hand, the definition of $g_n$, together with \eqref{eq:analytic-bound} and \eqref{eq:spectrum-bounds}, gives
\begin{equation*}
\|g_n\|_{L^2(\mathbb{S}^2)} =\frac{F_n}{|s_n|} \leq C(n+1)\Big(\frac{q}{\rho} \Big)^n.
\end{equation*}
Since $u_{N_L}(a\,\cdot)=T_Q\tilde{g}_L$, summing over $n=0,\,\ldots,\,L$ and applying the triangle inequality yields
\begin{equation}
\|u_{N_L}(a\,\cdot)- S_R \tilde{g}_L\|_{L^2(\mathbb{S}^2)} \leq \sum_{n=0}^L \|T_Qg_n-S_Rg_n\|_{L^2(\mathbb{S}^2)}
\leq \frac{Cq^{-2L}}{\sqrt{L+1}} \sum_{n=0}^L(n+1) \Big(\frac{q^2}{\rho} \Big)^n.
\label{eq:cubature error}
\end{equation}

Combining \eqref{eq:spectral truncation error} and \eqref{eq:cubature error} with the error decomposition \eqref{eq:E_L}, we establish \eqref{eq:refined-error}.

Finally, the refined convergence rates in \eqref{eq:regimes} follow by considering the three cases $q^2<\rho$, $q^2=\rho$, and $q^2>\rho$. In each case, the corresponding estimate is obtained by applying the appropriate bound for the geometric sum in \eqref{eq:refined-error}. This completes the proof.
\end{proof}

\subsection{Source strength of the MFS on a ball}
In this subsection, we investigate the source strength of the MFS approximation. Since the MFS approximation is a linear combination of fundamental solutions, its individual terms may have large magnitudes even when their sum remains small due to cancellation. Consequently, perturbations in the source coefficients may significantly affect the accuracy of the approximation. This motivates an analysis of the sensitivity of the MFS approximation to coefficient perturbations.

Suppose that the source coefficients are subject to relative perturbations satisfying
\begin{equation*}
|\delta\alpha_j|\leq\varepsilon|\alpha_j|, \quad j=1,\,\ldots,\,N_L,
\end{equation*}
where $\varepsilon>0$ denotes the relative perturbation level. For any $x\in\overline{B_a}$ and source point $y_j$ with $|y_j|=R>a$, we have
\begin{equation*}
|\Phi_k(x,\,y_j)| =\frac{1}{4\pi|x-y_j|} \leq \frac{1}{4\pi(R-a)}.
\end{equation*}
To quantify the magnitude of the source coefficients, we define the weighted source strength
\begin{equation*}
B_{N_L} :=\Big(\sum_{j=1}^{N_L} \frac{|\alpha_j|^2}{w_j} \Big)^{1/2}.
\end{equation*}
By the Cauchy--Schwarz inequality and the identity $\sum_{j=1}^{N_L}w_j=4\pi$, the total source strength satisfies
\begin{equation*}
T_{N_L} :=\sum_{j=1}^{N_L}|\alpha_j| \leq \sqrt{4\pi}\,B_{N_L}.
\end{equation*}
Therefore, the resulting perturbation in the MFS approximation satisfies
\begin{equation*}
\big| \delta u_{N_L}(x) \big| =\Big| \sum_{j=1}^{N_L}\delta\alpha_j \Phi_k(x,\,y_j) \Big|
\leq \frac{\varepsilon}{4\pi(R-a)}\sum_{j=1}^{N_L}|\alpha_j|
\leq \frac{\varepsilon}{\sqrt{4\pi}(R-a)}B_{N_L}. 
\end{equation*}
This estimate shows that the sensitivity of the MFS approximation to relative perturbations in the source coefficients is controlled by $B_{N_L}$. In particular, a large value of $B_{N_L}$ may lead to significant perturbations in the approximated field, even when the boundary approximation error is small. We emphasize that $B_{N_L}$ is defined using angular quadrature weights on $\mathbb{S}^2$, whereas the weighted source strength $B_N$ in Section~\ref{sec:MSF on a general domain} is defined using physical surface weights. Since the source points lie on $\partial B_R$, the two norms differ by a factor of $R$.

Moreover, by the definition of $B_{N_L}$ and the discrete isometry property \eqref{eq:discrete-isometry}, we obtain
\begin{equation*}
B_{N_L}^2 =\sum_{j=1}^{N_L}w_j| \tilde{g}_L(\hat{x}_j)|^2 =Q_L(| \tilde{g}_L|^2) =\| \tilde{g}_L \|_{L^2(\mathbb{S}^2)}^2.
\end{equation*}
Therefore, the weighted source strength coincides with the $L^2(\mathbb{S}^2)$ norm of the truncated single-layer density. In particular, the perturbation estimate shows that the sensitivity of the approximated field to relative coefficient perturbations is controlled by this norm.

We next establish bounds on the source strength of the constructive MFS approximation.
\begin{theorem}
\label{thm:bounded-strength}
Suppose that \eqref{eq:nonresonance} and \eqref{eq:analytic-bound} hold. For the coefficients defined by \eqref{eq:constructive-mfs}, we have
\begin{equation}
B_{N_L}^2 \leq C\sum_{\ell=0}^L (\ell+1)^2 \Big(\frac{q}{\rho} \Big)^{2\ell}.
\label{eq:exact-density-norm}
\end{equation}
Furthermore, it follows that
\begin{equation}
B_{N_L} \leq
\begin{cases}
C, & q<\rho,\\
C(L+1)^{3/2}, & q=\rho,\\
C(L+1)(q/\rho)^L, & q>\rho,
\end{cases}
\label{eq:coefficient-upper}
\end{equation}
where the constants $C$ may differ from line to line but are independent of $L$.
\end{theorem}

\begin{proof}
The orthogonality of spherical harmonics yields
\begin{equation*}
\|\tilde{g}_L\|_{L^2(\mathbb{S}^2)}^2
=\sum_{\ell=0}^L\|g_\ell\|_{L^2(\mathbb{S}^2)}^2
=\sum_{\ell=0}^L\frac{F_\ell^2}{|s_\ell|^2}.
\end{equation*}
Combining the spectral decay assumption \eqref{eq:analytic-bound} with the eigenvalue bounds \eqref{eq:spectrum-bounds}, we obtain \eqref{eq:exact-density-norm}.

To derive \eqref{eq:coefficient-upper}, set $t=(q/\rho)^2$. We distinguish three cases.

\emph{Case 1: $q<\rho$.}
In this case, we have $0<t<1$, and
\begin{equation*}
\sum_{\ell=0}^L(\ell+1)^2t^\ell
\leq\sum_{\ell=0}^{\infty}(\ell+1)^2t^\ell
=\frac{1+t}{(1-t)^3}.
\end{equation*}
It yields that $B_{N_L}\leq C$ uniformly in $L$.

\emph{Case 2: $q=\rho$.}
Here $t=1$, and we have
\begin{equation*}
\sum_{\ell=0}^L(\ell+1)^2 =\frac{(L+1)(L+2)(2L+3)}{6} \leq C(L+1)^3.
\end{equation*}
It follows that $B_{N_L}\leq C(L+1)^{3/2}$.

\emph{Case 3: $q>\rho$.}
In this case, $t>1$. Reversing the order of summation and using $(\ell+1)^2\leq(L+1)^2$, we obtain
\begin{equation*}
\sum_{\ell=0}^L(\ell+1)^2t^\ell \leq (L+1)^2t^L \sum_{j=0}^Lt^{-j}
\leq \frac{t}{t-1}(L+1)^2t^L.
\end{equation*}
Taking square roots yields $B_{N_L}\leq C(L+1)(q/\rho)^L$.

Combining the three cases establishes \eqref{eq:coefficient-upper}. This completes the proof.
\end{proof}

\section{The MFS on analytic domains}
\label{sec:MSF on a general domain}
In this section, we extend the convergence and stability analysis of the MFS from a ball to general domains with real-analytic boundaries. The spherical analysis in the preceding section demonstrates that analytic continuation beyond the source surface provides a sufficient condition for achieving convergence with uniformly bounded source strength. Under the nonresonance condition, the corresponding single-layer density has spherical-harmonic coefficients $f_{\ell m}/s_\ell$, and the densities constructed in the preceding section are its spectral truncations. We now formulate this mechanism for general analytic domains. In this setting, the constructive density is replaced by the existence of an analytic single-layer density, while the spherical cubature rule is replaced by positive quadrature rules on analytic surface patches. This construction yields root-exponential convergence in the number of source points while maintaining uniformly bounded source strength, although the explicit radius-dependent estimates available on a ball are no longer obtained.

\subsection{Constructive convergence and bounded source strength}
Our analysis is based on analytic continuation and quadrature approximation. Let $D\subset\mathbb{R}^3$ be a bounded, connected domain with real-analytic boundary $\Gamma=\partial D$, and assume that its exterior $\mathbb{R}^3\setminus\overline{D}$ is connected. We further assume that
\begin{equation*}
\overline{\Omega}\subset D, \qquad \operatorname{dist}(\overline{\Omega},\, \Gamma)>0.
\end{equation*}

We first establish a single-layer potential representation for Helmholtz solutions that admit an extension to a neighborhood of $\overline D$. 
\begin{lemma}
\label{lem:general-layer}
Suppose that there exist an open neighborhood $U$ of $\overline D$ and a solution $\widetilde u$ of the Helmholtz equation in $U$ such that $\widetilde u=u$ in $\Omega$. Then there exists a real analytic density function $\sigma$ on $\Gamma$ satisfying
\begin{equation}
\widetilde{u}(x)
=\int_\Gamma\Phi_k(x,y)\sigma(y)\,dS_y,
\qquad x\in D.
\label{eq:general-layer}
\end{equation}
\end{lemma}

\begin{proof}
Let $\nu$ denote the unit normal on $\Gamma$ pointing outward from $D$. Let $v$ be the unique radiating solution of the exterior Dirichlet problem
\begin{equation*}
\left\{
\begin{aligned}
& \Delta v+k^2v =0 \quad &&\text{in }\mathbb{R}^3\setminus\overline D,\\
& v =\widetilde{u} \quad &&\text{on }\Gamma, \\
& \lim_{r\to +\infty} r\Big( \frac{\partial v}{\partial r} - ikv \Big) =0 \quad && \text{as } r=|x|.
\end{aligned}
\right.
\end{equation*}
The exterior Dirichlet problem is uniquely solvable for every real $k>0$ under the stated geometric assumptions. Moreover, since $\Gamma$ and the Dirichlet data $\widetilde u|_\Gamma$ are real analytic, analytic boundary regularity implies that $\partial_\nu v$ is real analytic on $\Gamma$; see \cite[Chapter 6.6]{Morrey1966} for details. Throughout the proof, normal derivatives on $\Gamma$ are taken with respect to $\nu$ on both sides.

For each fixed $x\in D$, Green's representation formula applied to $\widetilde u$ gives
\begin{equation}
\widetilde{u}(x) =\int_\Gamma \big[ \Phi_k(x,\,y) \partial_\nu \widetilde{u}(y) -\widetilde{u}(y) \partial_{\nu} \Phi_k(x,\,y) \big]\,dS_y.
\label{eq:green-interior}
\end{equation}
Applying Green's second identity to $v$ and $\Phi_k(x,\cdot)$ in the exterior domain truncated by a sufficiently large sphere, we note that both functions satisfy the Sommerfeld radiation condition. Consequently, the boundary integral over the large sphere vanishes as its radius tends to infinity. It follows that
\begin{equation}
\int_\Gamma \big[ \Phi_k(x,\,y)\partial_\nu v(y) -v(y)\partial_{\nu}\Phi_k(x,\,y) \big]\,dS_y =0.
\label{eq:green-exterior-zero}
\end{equation}
Subtracting \eqref{eq:green-exterior-zero} from \eqref{eq:green-interior} and using the boundary condition $v=\widetilde u$ on $\Gamma$, we have
\begin{equation*}
\widetilde{u}(x) =\int_\Gamma \Phi_k(x,\,y) \big[ \partial_\nu\widetilde u(y) -\partial_\nu v(y) \big]\,dS_y, \quad x\in D.
\end{equation*}
Then, we obtain the single-layer representation \eqref{eq:general-layer} by defining $\sigma:=\partial_\nu \widetilde{u}-\partial_\nu v$. This completes the proof.
\end{proof}

To establish constructive convergence results for general analytic domains, we impose the following assumption on the parametrization of the source surface.
\begin{assumption}[Analytic patch parametrization]
\label{ass:patches}
Suppose that $\Gamma$ can be decomposed into $J$ surface patches with pairwise disjoint interiors up to common edges, given by
\begin{equation*}
\Gamma_r=\chi_r([-1,\,1]^2), \qquad r=1,\,\ldots,\,J.
\end{equation*}
Each parametrization $\chi_r$ is injective on $[-1,\,1]^2$, extends real analytically to a neighborhood of the closed square, and has rank two throughout that neighborhood. Moreover, the corresponding surface Jacobian
\begin{equation*}
J_r(s,\,t) :=\left| \partial_s\chi_r(s,\,t) \times\partial_t\chi_r(s,\,t) \right|
\end{equation*}
is bounded on $[-1,\,1]^2$.
\end{assumption}

To estimate the quadrature errors on analytic surface patches, we recall the following standard tensor-product Gauss--Legendre quadrature estimate, which follows from the corresponding one-dimensional estimate for analytic functions; see \cite[Theorem~2.1]{H-T2008} for details.
\begin{lemma}
\label{lem:analytic-quadrature}
Let $\mathcal{E}_\zeta$ be the Bernstein ellipse with parameter $\zeta>1$; see \cite{Trefethen2020} for details of Bernstein ellipse. Suppose that $H$ is holomorphic in a neighborhood of
$\overline{\mathcal{E}_\zeta}\times \overline{\mathcal{E}_\zeta}$ and there exists a constant $C_H>0$ such that
\begin{equation*}
\sup_{(s,\,t)\in \overline{\mathcal{E}_\zeta}\times \overline{\mathcal{E}_\zeta}} |H(s,\,t)| \leq C_H.
\end{equation*}
Then the $p\times p$ tensor product Gauss--Legendre quadrature rule satisfies
\begin{equation}
\Big| \int_{[-1,\,1]^2} H(s,\,t)\,ds\,dt -\sum_{i,j=1}^{p} \eta_i\eta_jH(\xi_i,\xi_j) \Big|
\leq C_\zeta C_H\zeta^{-2p},
\label{eq:analytic-quadrature}
\end{equation}
where $\xi_i$ and $\eta_i$ denote the nodes and weights of the $p$-point Gauss--Legendre rule on $[-1,\,1]$, respectively, and $C_\zeta>0$ depends only on $\zeta$.
\end{lemma}

The following theorem establishes convergence estimates and source-strength bounds for the constructive MFS approximation on general analytic domains.
\begin{theorem}
\label{thm:general}
Suppose that there exist an open neighborhood $U$ of $\overline D$ and a Helmholtz solution $\widetilde u$ in $U$ such that $\widetilde u=u$ in $\Omega$. Assume further that Assumption~\ref{ass:patches} holds. For each surface patch, let $\{\xi_i,\,\eta_i\}_{i=1}^p$ denote the nodes and weights of the $p$-point Gauss--Legendre quadrature rule on $[-1,\,1]$. Define
\begin{equation}
y_{rij} :=\chi_r(\xi_i,\, \xi_j),\quad w_{rij}:=\eta_i\eta_j J_r(\xi_i,\, \xi_j), \quad
\alpha_{rij} :=w_{rij}\sigma(y_{rij}), \quad N_p:=Jp^2,
\label{eq:surface-nodes}
\end{equation}
where $\sigma$ is the analytic density function given by Lemma~\ref{lem:general-layer}. The corresponding MFS approximation is
\begin{equation*}
u_{N_p}(x) :=\sum_{r=1}^J\sum_{i,\,j=1}^p \alpha_{rij} \Phi_k(x,\,y_{rij}).
\end{equation*}

Then, for every fixed nonnegative integer $m$, there exist constants $C_m,\,c>0$ (independent of $p$) such that
\begin{equation}
\|u-u_{N_p}\|_{C^m(\overline\Omega)} \leq C_m e^{-c\sqrt{N_p}}.
\label{eq:general-convergence}
\end{equation}
Moreover, the source coefficients satisfy
\begin{equation}
\sum_{r=1}^J\sum_{i,\,j=1}^p |\alpha_{rij}| \leq C, \qquad 
\Big( \sum_{r=1}^J\sum_{i,j=1}^p \frac{|\alpha_{rij}|^2}{w_{rij}} \Big)^{1/2} \leq C,
\label{eq:general-stability}
\end{equation}
where $C>0$ is independent of $p$.
\end{theorem}

\begin{proof}
By Lemma~\ref{lem:general-layer}, the solution $u$ admits a single-layer representation on $\Gamma$. Decomposing the surface integral into the $J$ patches, we obtain
\begin{equation*}
u(x) =\sum_{r=1}^J \int_{[-1,\,1]^2} H_{r,\,x}(s,t)\,ds\,dt, \qquad x\in\overline\Omega,
\end{equation*}
where
\begin{equation}
H_{r,\,x}(s,\,t) :=\Phi_k(x,\,\chi_r(s,\,t)) \sigma(\chi_r(s,\,t)) J_r(s,\,t).
\label{eq:patch-integrand}
\end{equation}

We first establish the existence of a common complex neighborhood in which the patch integrands admit uniformly bounded holomorphic extensions.

By Assumption~\ref{ass:patches}, each parametrization $\chi_r$ extends holomorphically to a complex neighborhood of $[-1,\,1]^2$. Since $\sigma$ is real analytic on $\Gamma$, the composition $\sigma\circ\chi_r$ also admits a holomorphic extension to a possibly smaller complex neighborhood.
To extend the surface Jacobian, consider
\begin{equation*}
G_r(z) := \bigl( \partial_s\chi_r(z)\times\partial_t\chi_r(z) \bigr) \cdot \bigl( \partial_s\chi_r(z)\times\partial_t\chi_r(z) \bigr), \quad z=(s,\,t)\in\mathbb{C}^2.
\end{equation*}
On the real parameter square, we obtain
\begin{equation*}
G_r(s,\,t)=J_r(s,\,t)^2>0.
\end{equation*}
Note that $J_r$ is bounded. Using continuity and compactness imply that, the values of $G_r$ remain in the open right half-plane for a sufficiently small complex neighborhood of $[-1,1]^2$. Consequently, $G_r$ admits a holomorphic square root in this neighborhood, with the branch chosen to agree with the positive surface Jacobian on the real square.

Define
\begin{equation*}
D_{r,\,x}(z) :=\sum_{\nu=1}^3 \big(x_\nu-\chi_{r,\,\nu}(z)\big)^2, \ x\in\overline\Omega, \quad d:=\operatorname{dist}(\overline\Omega,\, \Gamma)>0.
\end{equation*}
For real $(s,\,t) \in[-1,\,1]^2$, we have
\begin{equation*}
D_{r,\,x}(s,t) =|x-\chi_r(s,t)|^2\geq d^2.
\end{equation*}
By compactness of $\overline\Omega\times[-1,\, 1]^2$ and the finiteness of the patch family, the complex neighborhood can be chosen uniformly in $r$ and $x$ such that
\begin{equation*}
\operatorname{Re}D_{r,\, x}(z) > \frac{d^2}{2}.
\end{equation*}
Thus, $D_{r,\,x}$ admits a consistent holomorphic square root in this neighborhood. In particular, the analytic continuation of the Helmholtz kernel
\begin{equation*}
\Phi_k(x,\,\chi_r(z)) = \frac{\exp\bigl(\mathrm{i}k\sqrt{D_{r,\,x}(z)}\bigr)} {4\pi\sqrt{D_{r,\,x}(z)}},
\end{equation*}
is holomorphic and free of singularities there.
Since the number of patches is finite, we can choose $\zeta>1$ sufficiently close to one such that $\overline{\mathcal E_\zeta} \times \overline{\mathcal E_\zeta}$ is contained in a common complex neighborhood where all the extended patch integrands are holomorphic.

Furthermore, for every fixed multi-index $\beta$, the functions $\partial_x^\beta H_{r,x}$ admit uniformly bounded holomorphic extensions to the same product ellipse. More precisely, for every nonnegative integer $m$, there exists a constant $M_m>0$ such that
\begin{equation*}
\max_{\substack{1\leq r\leq J\\|\beta|\leq m}}
\sup |\partial_x^\beta H_{r,x}(z)| \leq M_m, \quad x\in\overline\Omega,\,z\in\overline{\mathcal E_\zeta}^{\,2}.
\end{equation*}
Applying Lemma~\ref{lem:analytic-quadrature} to each patch integrand and its spatial derivatives, and differentiating under the integral sign, we obtain
\begin{equation*}
| \partial_x^\beta u(x) -\partial_x^\beta u_{N_p}(x) | \leq
\sum_{r=1}^J \Big| \int_{[-1,1]^2} \partial_x^\beta H_{r,x}(s,t)\,ds\,dt -\sum_{i,j=1}^p \eta_i\eta_j \partial_x^\beta H_{r,x}(\xi_i,\xi_j) \Big|
\leq C_{\zeta,m}\zeta^{-2p},
\end{equation*}
uniformly for $x\in\overline\Omega$ and $|\beta|\leq m$.
Consequently, it follows that
\begin{equation*}
\|u-u_{N_p}\|_{C^m(\overline\Omega)}
\leq C_m\zeta^{-2p}.
\end{equation*}
Since $N_p=Jp^2$, we have
\begin{equation*}
\zeta^{-2p} =\exp\left(-\frac{2\log\zeta}{\sqrt J} \sqrt{N_p}\right).
\end{equation*}
Setting $c:=\frac{2\log\zeta}{\sqrt J}>0$, we obtain the convergence estimate \eqref{eq:general-convergence}.

It remains to establish the source-strength bounds \eqref{eq:general-stability}. Since the Gauss--Legendre weights are positive and satisfy $\sum_{i=1}^p \eta_i=2$, we have
\begin{equation*}
\sum_{r=1}^J\sum_{i,\,j=1}^p w_{rij} \leq 4\sum_{r=1}^J \|J_r\|_{L^\infty([-1,\,1]^2)} =:W< +\infty.
\end{equation*}
The coefficient definition then gives
\begin{equation*}
\sum_{r=1}^J\sum_{i,j=1}^p|\alpha_{rij}| \leq W \| \sigma\| _{L^\infty(\Gamma)},\quad
\sum_{r=1}^J\sum_{i,j=1}^p \frac{|\alpha_{rij}|^2}{w_{rij}} \leq W \| \sigma \|_{L^\infty(\Gamma)}^2.
\end{equation*}
These estimates are uniform in $p$ and establish \eqref{eq:general-stability}. This completes the proof.
\end{proof}

Theorem~\ref{thm:general} establishes the convergence and bounded source strength properties of the constructive MFS approximation under the analytic continuation assumption. In particular, analytic continuation beyond the source surface ensures the existence of exponentially convergent MFS approximations with uniformly bounded source strength. The following theorem provides a complementary necessary condition, showing that failure of Helmholtz continuation throughout the domain enclosed by the source surface forces the total source strength of any boundary-convergent MFS approximation to diverge.

\begin{theorem}
\label{thm:obstruction}
Let $D\subset\mathbb{R}^3$ be a bounded, connected domain with compact boundary $\Gamma$, and suppose that $\overline\Omega\subset D$. Assume that the Dirichlet problem in $\Omega$ is uniquely solvable.

Consider any sequence of MFS approximations $u_N(x):=\sum_{j=1}^{N} \alpha_j\Phi_k(x,\,y_j),\ y_j\in\Gamma$, whose boundary errors satisfy
\begin{equation}
\|u_N-f\|_{L^2(\partial\Omega)} \longrightarrow 0 \quad\text{as }N\to +\infty.
\label{eq:boundary-converges}
\end{equation}
If the physical solution $u$ admits no Helmholtz continuation to all of $D$, then the total source strength necessarily satisfies
\begin{equation}
T_N :=\sum_{j=1}^N |\alpha_j| \longrightarrow +\infty \quad\text{as }N\to +\infty.
\label{eq:TV-divergence}
\end{equation}
Moreover, if the positive source weights satisfy $\sup_N \sum_{j=1}^N w_j< +\infty$, then the corresponding weighted coefficient norm $B_N$ also tends to infinity.
\end{theorem}

\begin{proof}
We first show that boundary convergence with bounded total source strength implies the existence of a Helmholtz continuation of $u$ throughout $D$.

Suppose, to the contrary, that $T_N$ does not tend to infinity. Then there exist a constant $C>0$ and a subsequence, still indexed by $N$, such that
\begin{equation*}
T_N =\sum_{j=1}^N|\alpha_j| \leq C.
\end{equation*}
For any compact set $K\subset D$ and multi-index $\beta$, define
\begin{equation*}
M_{\beta,\,K} :=\max_{(x,\,y)\in K\times\Gamma} |\partial_x^\beta\Phi_k(x,\,y)|.
\end{equation*}
Since $K$ and $\Gamma$ are disjoint compact sets, the kernel derivatives are continuous and uniformly bounded on $K\times\Gamma$. The MFS representation yields
\begin{equation*}
\sup_{x\in K}|\partial_x^\beta u_N(x)| \leq \sum_{j=1}^N|\alpha_j| \sup_{x\in K} |\partial_x^\beta\Phi_k(x,\,y_j)|
\leq C M_{\beta,\,K}.
\end{equation*}
Thus, bounded total source strength implies uniform bounds on the MFS approximations and their derivatives on every compact subset of $D$, independently of the number and distribution of source points.

Moreover, the uniform continuity of the kernel derivatives on $K\times\Gamma$, together with the bound $T_N\leq C$, implies that the families $\{\partial_x^\beta u_N\}_N$ are equicontinuous on $K$. Applying the Arzelà--Ascoli theorem to the derivatives of order at most two and using a diagonal subsequence argument over a compact exhaustion of $D$, we obtain a further subsequence and a function $v\in C^2(D)$ such that
\begin{equation*}
u_N\longrightarrow v \qquad\text{in }C^2(K)
\end{equation*}
for every compact set $K\subset D$. Since all source points lie on $\Gamma=\partial D$, each $u_N$ satisfies the homogeneous Helmholtz equation in $D$. Passing to the limit in this equation gives
\begin{equation*}
(\Delta+k^2)v=0
\qquad\text{in }D.
\end{equation*}
Therefore, $v$ is a regular Helmholtz solution throughout $D$.

Since $\overline\Omega$ is a compact subset of $D$, the preceding convergence is uniform on $\overline\Omega$. Combining this with the assumed boundary convergence \eqref{eq:boundary-converges}, we obtain
\begin{equation*}
\|v-f\|_{L^2(\partial\Omega)} \leq \|v-u_N\|_{L^2(\partial\Omega)} +\|u_N-f\|_{L^2(\partial\Omega)}  \longrightarrow 0.
\end{equation*}
Thus, $v$ has the same Dirichlet boundary data as $u$. By uniqueness of the Dirichlet problem in $\Omega$, we conclude that
\begin{equation*}
v=u \qquad\text{in }\Omega.
\end{equation*}
Consequently, $v$ provides a Helmholtz continuation of $u$ throughout $D$, contradicting the hypothesis. This establishes \eqref{eq:TV-divergence}.
Note that $\sup_N \sum_{j=1}^N w_j< +\infty$, using the Cauchy--Schwarz inequality, we obtain that $B_N \longrightarrow +\infty$ as $N\to +\infty$. This completes the proof.
\end{proof}

\subsection{Sampling and regularized coefficient recovery}
\label{sec:regularization}
The preceding constructive convergence results establish the existence of MFS approximations with bounded source strength. However, for general analytic domains, the corresponding coefficients are not explicitly available because the single-layer density function is unknown. To develop a practical coefficient recovery procedure, we introduce a boundary sampling condition that relates the continuous boundary error to its discrete counterpart and provides a basis for the analysis of regularized least-squares methods.

Let $x_i\in\partial\Omega$ and $v_i>0$, $i=1,\ldots,M$, denote the boundary sampling points and their associated positive weights. For positive source weights $w_j$, $j=1,\ldots,N$, define
\begin{equation}
A_{ij} :=\sqrt{v_i}\,\Phi_k(x_i,y_j)\sqrt{w_j}, \quad z_j:=\frac{\alpha_j}{\sqrt{w_j}}, \quad b_i:=\sqrt{v_i}\,f(x_i).
\label{eq:scaled-matrix}
\end{equation}
With this scaling, we have
\begin{equation*}
B_N =\|z\|_2, \quad \|Az-b\|_2^2 =\sum_{i=1}^M v_i|u_N(x_i)-f(x_i)|^2.
\end{equation*}
Thus, the scaled formulation expresses the discrete boundary residual and the weighted source strength in terms of standard Euclidean norms, while accounting for the source quadrature weights.

We first establish a norm equivalence between the continuous and discrete boundary norms on the finite-dimensional MFS residual space.
\begin{lemma}
\label{lem:norming}
Fix source points $y_1,\,\ldots,\,y_N$ outside $\overline\Omega$. Let $f\in C(\partial\Omega)$, and define
\begin{equation}
V_N :=\operatorname{span} \{ f,\, \Phi_k(\cdot,\,y_1)|_{\partial\Omega},\, \ldots,\,\Phi_k(\cdot,\,y_N)|_{\partial\Omega} \}.
\label{eq:residual-space}
\end{equation}
Let $\{Q_m\}_{m\geq1}$ be a sequence of positive quadrature rules on $\partial\Omega$ of the form
\begin{equation*}
Q_m(g) :=\sum_{i=1}^{M_m}v_{m,i}g(x_{m,i}), \quad x_{m,i}\in\partial\Omega,\quad v_{m,i}>0.
\end{equation*}
Assume that
\begin{equation*}
Q_m(g)\longrightarrow \int_{\partial\Omega}g(x)\,dS_x  \quad\text{as }m\to\infty
\end{equation*}
for every $g\in C(\partial\Omega)$. Then, for each fixed $V_N$ and every $\varepsilon\in(0,\,1)$, there exists an integer $m_0=m_0(V_N,\, Q_m,\, \varepsilon)$ such that
\begin{equation}
(1-\varepsilon)\|\varphi\|_{L^2(\partial\Omega)}^2 \leq Q_m(|\varphi|^2) \leq (1+\varepsilon)\|\varphi\|_{L^2(\partial\Omega)}^2
\label{eq:norming}
\end{equation}
for all $\varphi\in V_N$ and all $m\geq m_0$.
\end{lemma}

\begin{proof}
Let $\tilde{n}:=\dim V_N$, and choose an $L^2(\partial\Omega)$-orthonormal basis $\{\psi_1,\,\ldots,\,\psi_{\tilde{n}}\}$ of $V_N$. Since $f$ is continuous and all source points lie outside $\overline\Omega$, each basis function $\psi_s$ is continuous on $\partial\Omega$.

For each quadrature rule $Q_m$, define the discrete Gram matrix $G^m\in\mathbb{C}^{\tilde{n}\times\tilde{n}}$ by
\begin{equation*}
G_{rs}^m :=\sum_{i=1}^{M_m} v_{m,i} \psi_s(x_{m,i})\overline{\psi_r(x_{m,i})}, \quad r,s=1,\ldots,\tilde{n}.
\end{equation*}
By the assumed convergence of the quadrature rules and the orthonormality of the basis, we have
\begin{equation*}
G_{rs}^m \longrightarrow \int_{\partial\Omega} \psi_s(x)\overline{\psi_r(x)}\,dS_x =\delta_{rs} \quad\text{as }m\to\infty,
\end{equation*}
where $\delta_{rs}$ denotes the Kronecker delta. Since $\tilde{n}$ is fixed, entrywise convergence implies convergence in the matrix operator norm. Consequently, for every $\varepsilon\in(0,\,1)$, there exists an integer $m_0=m_0(V_N,\,Q_m,\, \varepsilon)$ such that
\begin{equation*}
\|G^m-I_{\tilde{n}}\|_2\leq\varepsilon, \quad m\geq m_0,
\end{equation*}
where $I_{\tilde{n}}$ denotes the $\tilde{n}\times\tilde{n}$ identity matrix.

For any $\varphi\in V_N$, write
\begin{equation*}
\varphi=\sum_{s=1}^{\tilde{n}} c_s\psi_s, \quad c=(c_1,\ldots,c_{\tilde{n}})^\top\in\mathbb{C}^{\tilde{n}}.
\end{equation*}
It follows that $\|\varphi\|_{L^2(\partial\Omega)}^2=\|c\|_2^2$, whereas the discrete squared norm satisfies
\begin{equation*}
Q_m(|\varphi|^2) =c^*G^mc.
\end{equation*}
Therefore, for every $\varphi\in V_N$, we obtain
\begin{equation*}
\big| Q_m(|\varphi|^2) -\| \varphi \|_{L^2(\partial\Omega)}^2 \big| = |c^*(G^m-I_{\tilde{n}})c|
\leq \|G^m-I_{\tilde{n}}\|_2\|c\|_2^2 \leq \epsilon \| \varphi \|_{L^2(\partial\Omega)}^2.
\end{equation*}
This establishes \eqref{eq:norming} and completes the proof.
\end{proof}

We next establish error and stability estimates for MFS coefficient recovery using truncated singular value decomposition (TSVD).
\begin{theorem}
\label{thm:tsvd}
Let $A\in\mathbb{C}^{M\times N}$, $b\in\mathbb{C}^M$, and $b^\delta=b+e$, where $\|e\|_2\leq\delta$. For $\tau>0$, let $A_\tau^\dagger$ denote the truncated pseudoinverse of $A$, retaining only singular values strictly greater than $\tau$, and define
\begin{equation*}
z_\tau:=A_\tau^\dagger b^\delta, \quad B_N^\tau:=\|z_\tau\|_2.
\end{equation*}

\textup{(i)} Suppose that there exists $z_*\in\mathbb{C}^N$ satisfying
\begin{equation}
\|Az_*-b\|_2\leq\eta,
\qquad
\|z_*\|_2\leq B_*.
\label{eq:good-vector}
\end{equation}
Then the TSVD solution satisfies
\begin{equation}
\|Az_\tau-b\|_2 \leq\eta+\tau B_*+\delta, \quad
\|z_\tau\|_2 \leq B_*+\frac{\eta+\delta}{\tau}.
\label{eq:tsvd-norm}
\end{equation}

\textup{(ii)} Assume that the chosen boundary quadrature rule, with nodes $x_i$ and positive weights $v_i$, satisfies the sampling inequality \eqref{eq:norming} for some $\epsilon\in(0,\,1)$. Suppose that an MFS approximation $u_N^*$ constructed using the same source points satisfies
\begin{equation*}
\|u_N^*-f\|_{L^2(\partial\Omega)} \leq \varepsilon_N, \quad
\Big( \sum_{j=1}^N\frac{|\alpha_j^*|^2}{w_j} \Big)^{1/2} \leq B_*,
\end{equation*}
where $\alpha_j^*$ are the source coefficients of $u_N^*$.

Let $u_N^\tau$ denote the recovered MFS approximation with coefficients $\alpha_j^\tau:=\sqrt{w_j}(z_\tau)_j,\ j=1,\ldots,N$. Then the recovered approximation satisfies
\begin{equation}
\|u_N^\tau-f\|_{L^2(\partial\Omega)} \leq c_b^{-1/2} \left( \sqrt{C_b}\,\varepsilon_N+\tau B_*+\delta \right), \quad
B_N^\tau \leq B_*+\frac{\sqrt{C_b}\,\varepsilon_N+\delta}{\tau},
\label{eq:recovered-boundary}
\end{equation}
where $c_b=1-\epsilon$ and $C_b=1+\epsilon$.
\end{theorem}

\begin{proof}
We first prove \textup{(i)}. Let $P_\tau$ and $Q_\tau$ denote the orthogonal projections onto the left and right singular-vector subspaces associated with the singular values of $A$ that are strictly greater than $\tau$, respectively. By the singular value decomposition, we have
\begin{equation*}
AA_\tau^\dagger=P_\tau,
\qquad
A_\tau^\dagger A=Q_\tau,
\end{equation*}
together with
\begin{equation*}
\|A_\tau^\dagger\|_2\leq\tau^{-1},
\qquad
\|(I-P_\tau)A\|_2\leq\tau.
\end{equation*}

Write $r_*= b-Az_*$. From the definition of $z_\tau$, we have
\begin{equation*}
Az_\tau-b =P_\tau(b+e)-b =-(I-P_\tau)Az_* -(I-P_\tau)r_*+P_\tau e,
\end{equation*}
and 
\begin{equation*}
z_\tau = A_\tau^\dagger(Az_*+r_*+e) =Q_\tau z_*+A_\tau^\dagger(r_*+e).
\end{equation*}
Using the triangle inequality and the projection estimates, we obtain
\begin{equation*}
\|Az_\tau-b\|_2 \leq \tau B_*+\eta+\delta,  \quad \|z_\tau\|_2 \leq B_*+\frac{\eta+\delta}{\tau}
\end{equation*}
This establishes \eqref{eq:tsvd-norm} and completes the proof of \textup{(i)}.

We next prove \textup{(ii)}. Let $z_*$ be the scaled coefficient vector associated with $u_N^*$, namely,
\begin{equation*}
(z_*)_j=\frac{\alpha_j^*}{\sqrt{w_j}}, \quad \|z_*\|_2\leq B_*.
\end{equation*}
Since $u_N^*$ is constructed using the prescribed source points, the upper bound in the sampling inequality \eqref{eq:norming} gives
\begin{equation*}
\|Az_*-b\|_2^2 = \sum_{i=1}^M v_i|u_N^*(x_i)-f(x_i)|^2 \leq C_b \varepsilon_N^2.
\end{equation*}
Thus, the hypotheses of \textup{(i)} are satisfied with $\eta=\sqrt{C_b}\,\varepsilon_N$.
Applying \eqref{eq:tsvd-norm} and recalling that $B_N^\tau=\|z_\tau\|_2$, we immediately obtain
\begin{equation*}
B_N^\tau \leq B_*+\frac{\sqrt{C_b}\,\varepsilon_N+\delta}{\tau}.
\end{equation*}

On the other hand, the lower bound in \eqref{eq:norming} therefore yields
\begin{equation*}
c_b\|u_N^\tau-f\|_{L^2(\partial\Omega)}^2 \leq \sum_{i=1}^M v_i|u_N^\tau(x_i)-f(x_i)|^2 =\|Az_\tau-b\|_2^2.
\end{equation*}
Combining this inequality with \eqref{eq:tsvd-norm}, we obtain
\begin{equation*}
\|u_N^\tau-f\|_{L^2(\partial\Omega)} \leq c_b^{-1/2} \Big( \sqrt{C_b}\,\varepsilon_N +\tau B_*+\delta \Big).
\end{equation*}
This establishes \eqref{eq:recovered-boundary} and completes the proof.
\end{proof}

Theorem~\ref{thm:tsvd} shows that the approximation error and source strength of the recovered MFS solution can be controlled simultaneously by a suitable choice of the truncation threshold. In particular, suppose that $B_*$ remains uniformly bounded and $\varepsilon_N+\delta>0$. Choosing $\tau \sim \varepsilon_N+\delta$ yields
\begin{equation*}
\|u_N^\tau-f\|_{L^2(\partial\Omega)} =O(\varepsilon_N+\delta), \quad B_N^\tau=O(1),
\end{equation*}
provided that the sampling constants remain uniform in $N$.

\section{Numerical experiments}
\label{sec:Numerical experiment}

In this section, we present numerical experiments to investigate the influence of source-surface placement on the boundary approximation error and source strength. Throughout the numerical experiments, we fix the wavenumber $k=2$. Since both physical domains considered below are contained in the unit ball $B_1$, domain monotonicity of the Dirichlet eigenvalues gives
\begin{equation*}
\lambda_1(\Omega) \geq \lambda_1 (B_1) =\pi^2>k^2.
\end{equation*}
Therefore, the nonresonance condition \eqref{eq:nonresonance} is satisfied in both cases. We report absolute boundary $L^2$ errors with respect to the physical surface measure and evaluate the MFS approximations using \eqref{eq:mfs}.

We first examine the constructive MFS approximation on the unit ball.
\begin{example}[MFS on the unit ball]
\label{exa:MFS on the unit ball}
Let $\Omega=B_1$, and prescribe the exact solution
\begin{equation*}
u(x) = \Phi_k(x,\,\rho e_3), \quad \rho=1.6, \quad e_3=(0,\,0,\,1).
\end{equation*}
Since the location of the singularity is known, we can vary the source radius $R=q$ while keeping the boundary data fixed.
\end{example}

We construct the MFS approximation by setting $\alpha_j=w_j \tilde{g}_L(\hat{x}_j)$ at the $N_L=(L+1)(2L+1)$ cubature nodes introduced in Lemma~\ref{lem:product-cubature}. We consider $L=4,\,8,\,\ldots,\,32$ and source radii $q=1.15$, $\sqrt{1.6}$, $1.45$, $1.6$, and $2$. To evaluate the boundary error $E_L$, we integrate the squared boundary residual directly over the unit sphere using a product quadrature rule independent of the source construction. Specifically, we use $6(L+5)$ Gauss--Legendre nodes in $\cos\theta\in[-1,\,1]$ and $18(2L+1)$ equally spaced midpoint nodes in the azimuthal interval $[0,\,2\pi)$. The square root of the resulting integral gives $E_L$.

To assess the accuracy of this evaluation, we repeat the integration using $4(L+5)$ Gauss--Legendre nodes and $12(2L+1)$ azimuthal midpoint nodes. The relative differences in $E_L$, measured with respect to the finer-grid values, remain below $3.2\times10^{-5}$ for all 40 combinations of $L$ and $q$. Furthermore, the norm of the boundary residual projected onto spherical-harmonic degrees $0,\,\ldots,\,L$, computed from the source moments, remains below $2.2\times10^{-12}$ in all cases, consistent with the exact low-mode reproduction property \eqref{eq:low-modes-exact}.

\begin{figure}[htbp]
 \centering
 \includegraphics[width=0.96\linewidth]{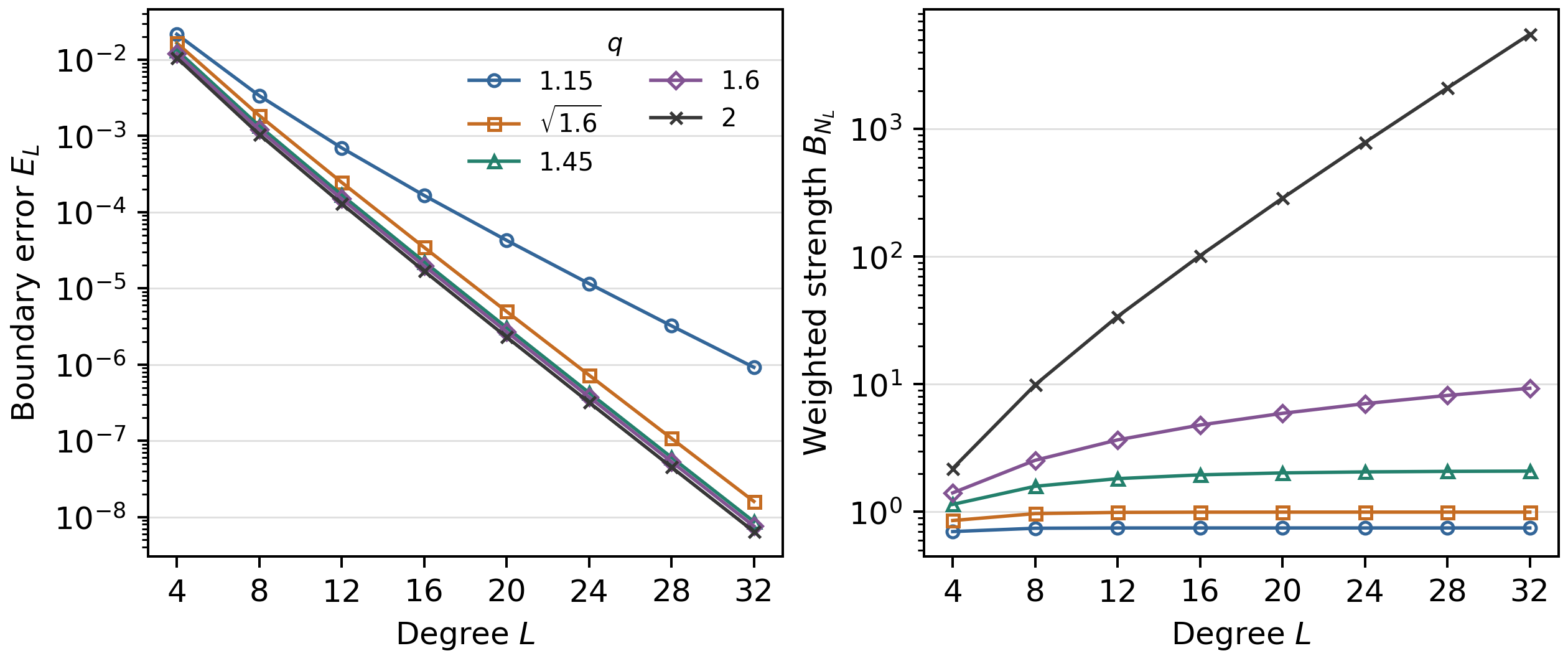}
 \caption{Constructive MFS approximation on the unit ball with a singularity at $\rho=1.6$. Each curve corresponds to a fixed source radius $q$. The cases $q=1.45$, $1.6$, and $2$ exhibit nearly coincident boundary errors but substantially different weighted source strengths. Colors and markers distinguish the source radii and are consistent across both panels.}
\label{fig:num-ball}
\end{figure}

Figure~\ref{fig:num-ball} illustrates the two thresholds appearing in the convergence estimates \eqref{eq:regimes} and the source-strength bounds \eqref{eq:coefficient-upper}. For $q=1.15$, $\sqrt{1.6}$, and $1.45$, the measured decay exponents
\begin{equation*}
-(\log E_{20} -\log E_{32})/(20-32) 
\end{equation*}
are $0.320$, $0.478$, and $0.489$, respectively. The corresponding geometric decay exponents appearing in the theoretical error bounds \eqref{eq:regimes},
\begin{equation*}
\min\{2\log q,\, \log\rho\},
\end{equation*}
are $0.280$, $0.470$, and $0.470$, respectively. The measured exponents are slightly larger than the corresponding theoretical values, which is consistent with the fact that the theoretical estimates provide upper bounds on the approximation error rather than exact asymptotic rates.

The smallest source radius yields a slower observed convergence rate. Once $q$ exceeds $\sqrt{\rho}$, the measured decay rates vary only slightly, consistent with the spectral tail of the boundary data governing the dominant exponential scale. Since the theoretical error estimates may contain algebraic factors in $L$, decay rates measured over a finite range of $L$ need not coincide with the geometric exponents in the upper bounds. Since $N_L=(L+1)(2L+1)$, exponential convergence in $L$ corresponds to root-exponential convergence in the number of source points.

The second threshold becomes apparent when comparing the source strengths, even when the boundary error curves nearly coincide. At $L=32$, increasing $q$ from $1.45$ to $2$ reduces $E_L$ only from $8.68\times10^{-9}$ to $6.43\times10^{-9}$. In contrast, the weighted source strength $B_{N_L}$ increases from $2.09$ to $5.54\times10^3$, while the total source strength $T_{N_L}$ increases from $1.21$ to $1.35\times10^4$.
At $q=\rho$, the Hankel-function quotient in the expression for $\tilde{g}_L$ equals one. By spherical-harmonic orthogonality and the discrete isometry property \eqref{eq:discrete-isometry}, the weighted source strength is given exactly by
\begin{equation*}
B_{N_L} =\frac{L+1}{\sqrt{4\pi}},
\end{equation*}
which yields $B_{N_L}=9.31$ at $L=32$. When $q>\rho$, the source sphere encloses the singularity of the exact solution. In this regime, Theorem~\ref{thm:obstruction} implies that the total source strength $T_{N_L}$ must diverge along any boundary-convergent sequence supported on the fixed source sphere.

We next investigate the constructive MFS approximation on a triaxial ellipsoid to illustrate the convergence and source-strength estimates established in Theorem~\ref{thm:general}.
\begin{example}[MFS on an ellipsoid]
\label{exa:MFS on an ellipsoid}
Let
\begin{equation}
D_a =\operatorname{diag}(1,\, 0.8,\, 0.65), \quad \partial\Omega =D_a\mathbb{S}^2,
\label{eq:D_a}
\end{equation}
and choose the source surface
\begin{equation*}
\Gamma=H\mathbb{S}^2, \quad H=1.8 D_a.
\end{equation*}
To examine the constructive approximation in Theorem~\ref{thm:general}, we prescribe the analytic density
\begin{equation*}
    \sigma(y) =1+0.3y_1+0.2\mathrm{i}y_3, \quad y\in \Gamma,
\end{equation*}
and define the exact solution $u(x),\,x\in \Omega$ as the corresponding single-layer potential on $\Gamma$.
\end{example}

We partition the source surface into six patches by mapping the faces of the cube onto the ellipsoid. On each face, let $x$ have one coordinate fixed at $\pm 1$ and two free coordinates $(s,\,t) \in[-1,\,1]^2$. Setting $\hat x=x/|x|$, the patch parametrization and its surface Jacobian are given by
\begin{equation*}
\chi(s,\,t)=H\hat x, \quad J(s,\,t)=\frac{\det(H)|H^{-T}\hat x|}{|x|^3}.
\end{equation*}
We apply the $p\times p$ Gauss--Legendre product rule on each patch and set $\alpha_j=w_j \sigma(y_j)$, where $w_j$ are the physical surface weights defined in \eqref{eq:surface-nodes}. The total number of source points is therefore $N_p=6p^2$.

To obtain a reference solution computed using an independent quadrature rule, we evaluate the single-layer potential on $\Gamma$ using latitude--longitude quadrature with 72 Gauss--Legendre nodes in $\cos\theta$ and 145 equally spaced azimuthal nodes. The corresponding surface Jacobian is
\begin{equation*}
\det(H)|H^{-T}\hat{x}|, \quad \hat{x}\in\mathbb{S}^2.
\end{equation*}
As a consistency check, we repeat the reference integration on a $56\times113$ grid. The resulting change in the reference boundary trace is less than $7\times10^{-15}$ in the sampled boundary norm. We evaluate the physical boundary error $\mathrm{E}_{N_p}$ on a separate $48\times97$ grid on $\partial\Omega$, using the corresponding physical surface measure. Repeating the error evaluation on a $32\times65$ grid changes the values reported in Table~\ref{tab:num-patches} by less than $2\times10^{-6}$ in relative terms.

\begin{table}[htbp]
 \centering
 \caption{Constructive MFS approximation on the triaxial ellipsoid using tensor-product Gauss--Legendre quadrature on six analytic surface patches. The source-strength measures $B_{N_p}$ and $T_{N_p}$ are computed using the physical source-surface weights.}
 \label{tab:num-patches}
 \begin{tabular}{rrrrr}
 \toprule
 $p$ & $N_p$ & $\mathrm{E}_{N_p}$ & $B_{N_p}$ & $T_{N_p}$\\
 \midrule
 3  &   54 & $1.55\times10^{-1}$ & 5.5262 & 27.8681\\
 5  &  150 & $1.46\times10^{-2}$ & 5.4716 & 27.2765\\
 7  &  294 & $1.79\times10^{-3}$ & 5.4704 & 27.2609\\
 9  &  486 & $3.10\times10^{-4}$ & 5.4704 & 27.2605\\
 11 &  726 & $6.46\times10^{-5}$ & 5.4704 & 27.2605\\
 13 & 1014 & $1.47\times10^{-5}$ & 5.4704 & 27.2605\\
 15 & 1350 & $3.50\times10^{-6}$ & 5.4704 & 27.2605\\
 \bottomrule
 \end{tabular}
\end{table}

The results in Table~\ref{tab:num-patches} demonstrate rapid convergence of the constructive MFS approximation as the quadrature order increases. For $9 \leq p \leq 15$, each increment of two in $p$ reduces the boundary error by approximately a factor of four, consistent with the root-exponential convergence estimate in Theorem~\ref{thm:general}. Meanwhile, both source strength measures stabilize as $p$ increases, approaching $\|\sigma\|_{L^2(\Gamma)}$ and $\|\sigma\|_{L^1(\Gamma)}$, respectively. These observations are consistent with the uniform source-strength bounds in \eqref{eq:general-stability}.

Finally, we investigate the recovery of MFS coefficients from noisy Dirichlet boundary data using truncated singular value decomposition (TSVD).
\begin{example}[Recovery from noisy Dirichlet samples]
\label{exa:Recovery from noisy Dirichlet samples}
Using the same ellipsoidal geometry and surface patches as in Example~\ref{exa:MFS on an ellipsoid}, we prescribe the exact plane-wave solution
\begin{equation*}
u(x)=\exp(\mathrm{i}k\,\hat{d}\cdot x),
\qquad
\hat{d}=\frac{(1,2,3)}{\sqrt{14}},
\end{equation*}
and recover the MFS source coefficients from its Dirichlet boundary data.
\end{example}

We assemble the weighted matrix and data defined in \eqref{eq:scaled-matrix} using $p=12$ on the source patches ($N=864$) and 17 nodes per coordinate on the boundary patches ($M=1734$).
To simulate measurement noise, we perturb the weighted data vector $b$ by a complex Gaussian noise vector $e$, scaled such that
\begin{equation*}
\delta=\|e\|_2 =10^{-4}\|b\|_2 =2.89\times10^{-4}.
\end{equation*}
For a relative singular-value cutoff $\tilde{\tau}$, the corresponding absolute threshold in Theorem~\ref{thm:tsvd} is given by
\begin{equation*}
\tau=\tilde{\tau}\sigma_1(A), \quad \sigma_1(A)=0.5091,
\end{equation*}
where $\sigma_1(A)$ denotes the largest singular value of $A$. Only singular values strictly greater than $\tau$ are retained in the TSVD reconstruction.

Table~\ref{tab:num-tsvd} presents the recovery results for different truncation thresholds. To measure the amplification of the prescribed noise realization in the recovered coefficient vector, we define
\begin{equation*}
G_\tau:=\frac{\|A_\tau^\dagger e\|_2}{\delta}.
\end{equation*}
Increasing the relative cutoff $\tilde{\tau}$ from $10^{-12}$ to $10^{-4}$ reduces $G_\tau$ by nearly eight orders of magnitude, consistent with the theoretical bound $G_\tau\leq1/\tau$.

At the smallest relative cutoff $\tilde{\tau}=10^{-12}$, the independently evaluated boundary error $\mathrm{E}_N$ is more than six times the discrete residual $\|Az_\tau-b\|_2$. In contrast, at $\tilde{\tau}=10^{-4}$, the two quantities differ by less than $6\%$, indicating improved agreement between the sampled residual and the independently evaluated boundary error. Increasing the cutoff further to $\tilde{\tau}=10^{-2}$ introduces substantial truncation error, increasing the boundary error by approximately a factor of $55$. Among the tested cutoffs, $\tilde{\tau}=10^{-4}$ yields the smallest independently evaluated boundary error for this data set.

\begin{table}[htbp]
 \centering
 \caption{TSVD recovery of the plane-wave solution from noisy Dirichlet data. The retained rank denotes the number of singular values exceeding the truncation threshold.}
 \label{tab:num-tsvd}
 \begin{tabular}{rrrrrr}
 \toprule
 $\tilde{\tau}$ & Retained rank & $\|Az_\tau-b\|_2$ & $\mathrm{E}_N$ & $B_N^\tau$ & $G_\tau$\\
 \midrule
 $10^{-12}$ & 753 & $1.92\times10^{-4}$ & $1.19\times10^{-3}$ & $4.44\times10^7$ & $1.44\times10^{11}$\\
 $10^{-8}$  & 485 & $1.61\times10^{-4}$ & $1.66\times10^{-4}$ & $5.68\times10^3$ & $1.90\times10^7$\\
 $10^{-6}$  & 308 & $1.39\times10^{-4}$ & $1.35\times10^{-4}$ & $66.4$           & $2.07\times10^5$\\
 $10^{-4}$  & 145 & $1.16\times10^{-4}$ & $1.10\times10^{-4}$ & $12.3$           & $1.97\times10^3$\\
 $10^{-2}$  &  36 & $6.10\times10^{-3}$ & $6.10\times10^{-3}$ & $12.0$           & $10.3$\\
 \bottomrule
 \end{tabular}
\end{table}

\section{Conclusions}
\label{sec:Conclusion}

In this paper, we investigated the convergence and stability of the method of fundamental solutions for the three-dimensional Helmholtz equation, with particular emphasis on the relationship between analytic continuation and source placement. For a ball, spherical-harmonic analysis yielded constructive convergence estimates and explicit source-strength bounds, revealing how the source radius and the analytic continuation properties of the solution influence approximation accuracy and coefficient growth. For general analytic domains, an analytic single-layer representation combined with Gaussian quadrature on surface patches established root-exponential convergence in the number of source points while maintaining uniformly bounded source strength under suitable continuation assumptions. Conversely, we proved that failure of Helmholtz continuation throughout the domain enclosed by the source surface forces the total source strength of any boundary-convergent MFS sequence to diverge.
We also investigated regularized coefficient recovery from noisy Dirichlet boundary data. Under an appropriate boundary sampling condition, the TSVD analysis provided error and source-strength estimates in terms of the truncation threshold, noise level, and existence of an approximation with bounded source strength. 
Numerical experiments on a ball and a triaxial ellipsoid were consistent with the theoretical results and illustrated the effects of source placement and regularization on approximation accuracy and numerical stability.

\bigskip
{\bf Acknowledgement:} This work was supported by the Big Data Computing Center of Southeast University.

\end{sloppypar}

\begin{thebibliography}{99}
\setlength{\itemsep}{0mm}

\bibitem{A-H2019} B. Adcock, D. Huybrechs, Frames and numerical approximation, SIAM Rev., 61 (2019), 443--473.

\bibitem{A-H2020} B. Adcock, D. Huybrechs, Frames and numerical approximation II: Generalized sampling, J. Fourier Anal. Appl., 26 (2020), 87.

\bibitem{Alves2009} C. J. S. Alves, On the choice of source points in the method of fundamental solutions, Eng. Anal. Bound. Elem., 33 (2009), 1348--1361.

\bibitem{A-A2024} C. J. S. Alves, P. R. S. Antunes, Wave scattering problems in exterior domains with the method of fundamental solutions, Numer. Math., 156 (2024), 375--394.

\bibitem{Antunes2018} P. R. S. Antunes, A numerical algorithm to reduce ill-conditioning in meshless methods for the Helmholtz equation, Numer. Algorithms, 79 (2018), 879--897.

\bibitem{A-C-S2024} P. R. S. Antunes, H. Calunga, P. Serranho, Improving the conditioning of the method of fundamental solutions for the Helmholtz equation on domains in polar or elliptic coordinates, Appl. Math. Comput., 482 (2024), 128969.

\bibitem{A-S-S2025} P. R. S. Antunes, V. Santos, P. Serranho, The MFS-SVD method for the Laplace equation in three dimensions, SIAM J. Sci. Comput., 47 (2025),  A454--A471.

\bibitem{Atkinson1982} K. Atkinson, Numerical integration on the sphere, J. Austral. Math. Soc. Ser. B, 23 (1981/82), 332--347.

\bibitem{A-H2012} K. Atkinson, W. Han, Spherical Harmonics and Approximations on the Unit Sphere: An Introduction, Springer, Heidelberg, 2012.

\bibitem{B-B2008} A. H. Barnett, T. Betcke, Stability and convergence of the method of fundamental solutions for Helmholtz problems on analytic domains, J. Comput. Phys., 227 (2008), 7003--7026.

\bibitem{Bogomolny1985} A. Bogomolny, Fundamental solutions method for elliptic boundary value problems, SIAM J. Numer. Anal., 22 (1985), 644--669.

\bibitem{C-H2020} A. H. Cheng, Y. Hong, An overview of the method of fundamental solutions—solvability, uniqueness, convergence, and stability, Eng. Anal. Bound. Elem., 120 (2020), 118--152.

\bibitem{Davies1995} E. B. Davies, Spectral Theory and Differential Operators, Cambridge University Press, Cambridge, 1995.

\bibitem{F-K1998} G. Fairweather, A. Karageorghis, The method of fundamental solutions for elliptic boundary value problems, Adv. Comput. Math., 9 (1998) 69--95.

\bibitem{F-K-M2003} G. Fairweather, A. Karageorghis, P. A. Martin, The method of fundamental solutions for scattering and radiation problems, Eng. Anal. Bound. Elem., 27 (2003), 759--769.

\bibitem{H-T2008} N. Hale, L. N. Trefethen, New quadrature formulas from conformal maps, SIAM J. Numer. Anal., 46 (2008), 930--948.

\bibitem{H-I-M2024} H. T. Hoang, F. Izsák, G. Maros, Method of fundamental solutions: new approximation results and applications, J. Comput. Appl. Math., 448 (2024), 115934.

\bibitem{K-L2011} A. Karageorghis, D. Lesnic, Application of the MFS to inverse obstacle scattering problems, Eng. Anal. Bound. Elem., 35 (2011), 631--638.

\bibitem{Kitagawa1988} T. Kitagawa, On the numerical stability of the method of fundamental solution applied to the Dirichlet problem, Japan J. Appl. Math., 5 (1988), 123--133.

\bibitem{Li2008} X. Li, Convergence of the method of fundamental solutions for Poisson's equation on the unit sphere, Adv. Comput. Math., 28 (2008), 269--282.

\bibitem{Morrey1966} C. B. Morrey, Jr., Multiple Integrals in the Calculus of Variations, Springer-Verlag, New York, 1966.

\bibitem{S-W2000} I. H. Sloan and R. S. Womersley, Constructive polynomial approximation on the sphere, J. Approx. Theory, 103 (2000), 91--118.

\bibitem{Trefethen2020} L. N. Trefethen, Approximation Theory and Approximation Practice. Extended edition, Society for Industrial and Applied Mathematics, Philadelphia, 2020.
\end{thebibliography}
\end{document}